\documentclass[reqno,tbtags,intlimits,a4paper,oneside,12pt]{amsart}
\usepackage[cp1251]{inputenc}%
\usepackage[english]{babel}
\usepackage{amssymb,upref,calc,url}
\usepackage[mathscr]{eucal}
\usepackage{graphicx}
\usepackage{amsmath,amscd,amsthm,verbatim}
\usepackage[all]{xy}
\usepackage[in]{fullpage}
\newtheorem{thm}{\hskip\parindent Theorem}[section]

\theoremstyle{definition}

\begin{document}

\title{Korteweg--de Vries relations in the field of~hyperelliptic functions}
\author{E.\,Yu.~Bunkova}
\address{Steklov Mathematical Institute of Russian Academy of Sciences, Moscow, Russia}
\email{bunkova@mi-ras.ru}

\begin{abstract}
We study a new and natural set of relations in the field of hyperelliptic functions. We give a new solution to the problem of generalization of the differential equation for the Weierstrass $\wp$-function to the hyperelliptic case.
\end{abstract} \maketitle
 
\section{Introduction} \label{S0}

The Weierstrass $\wp$-function $\wp(z)$ (see \cite{WW}) satisfies the differential equation
\begin{equation} \label{dWei}
\wp'^2(z) = 4 \wp^3(z) - g_2 \wp(z) - g_3,
\end{equation}
where the constants $g_2$, $g_3$ are called the invariants. For general $g_2$, $g_3$ the function $\wp(z)$ is defined on the Jacobian variety of the elliptic curve corresponding to eq. \eqref{dWei}, namely the algebraic curve with affine part
\begin{equation} \label{ecur}
\{(x,y) \in \mathbb{C}^2 \colon y^2 = 4 x^3 - g_2 x - g_3\}.
\end{equation}

There is the well-known problem to genealize eq. \eqref{dWei} to the case of hyperelliptic curves. It has been solved previously.
Namely, in \cite{BEL97Art} the fundamental cubic relations were obtained in the hyperelliptic case, see Section 3.1 in \cite{BEL97Art} and Section 4.2 in \cite{BEL97Book}.

In this work we present a new solution to this problem. By differentiating eq. \eqref{dWei} with respect to $z$ and dividing by $\wp'(z)$ we obtain
\begin{equation} \label{dWei2}
2 \wp''(z) = 12 \wp^2(z) - g_2.
\end{equation}
By differentiating eq. \eqref{dWei2} with respect to $z$ and dividing by 2 we obtain
\begin{equation} \label{dWei3}
\wp'''(z) = 12 \wp(z) \wp'(z).
\end{equation}
Therefore equations \eqref{dWei} and \eqref{dWei3} are equivalent, the invariants $g_2$, $g_3$ being constants of integration. Setting $u = 2 \wp(z)$, we obtain the stationary Korteweg--de Vries equation
\[
u''' - 6 u u' = 0.
\]

We rewrite equations \eqref{dWei} and \eqref{dWei2} as expressions for the invariants in terms of the Weierstrass $\wp$-function and its derivatives in $z$:
\begin{align}
g_2 &= 12 \wp^2(z) - 2 \wp''(z), &
g_3 &= 4 \wp^3(z) - g_2 \wp(z) - \wp'^2(z). \label{Weiinv}
\end{align}
In the hyperelliptic case the formulas corresponding to the expressions \eqref{Weiinv} have been given in Corollary 5.2 and Lemma 5.3 in \cite{BB22}.

In the present work we focus on a natural generalization of the relation  \eqref{dWei3} to the hyperelliptic case based on formulas from \cite{BB24} and our recent results in the theory of Korteweg--de Vries hierarchies \cite{BB26}. The resulting relations are given in Theorem \ref{maint}.

For the hyperelliptic case we consider the field of hyperelliptic functions that is based on the multidimensional $\sigma$-function theory, see \cite{BEL97Art, BEL97Book}. The $g$-dimensional Kleinian sigma-function $\sigma(z, \lambda)$ depends on the variables $z = (z_1, z_3, \ldots, z_{2g-1}) \in \mathbb{C}^g$ and on the parameters $\lambda \in \mathbb{C}^{2g}$. For general $\lambda$ the parameters correspond to the parameters of a hyperelliptic curve of genus $g$ with affine part
\begin{equation} \label{hecur}
\{(x,y) \in \mathbb{C}^2 \colon y^2 = x^{2g+1} + \lambda_4 x^{2g-1} + \lambda_6 x^{2g-2} + \ldots + \lambda_{4g} x + \lambda_{4g+2}\},
\end{equation}
see \cite{BB22, BBFor24} for details. The functions
\begin{equation} \label{feq}
\wp_{k_1, k_2, \ldots, k_n} = - \partial_{k_1} \partial_{k_2} \ldots \partial_{k_n} \ln \sigma(z, \lambda),
\end{equation}
where $n \geqslant 2$ and $k_{m}$ for $1 \leqslant m \leqslant n$ are odd positive integers not greater than $2g - 1$, are defined on the Jacobian variety of the hyperelliptic curve \eqref{hecur}.

We note that in the notation \eqref{feq} the function $\wp(z)$ in \eqref{dWei3} corresponds to $\wp_{1,1}$, the function~$\wp'(z)$ corresponds to $\wp_{1,1,1}$, and the function $\wp'''(z)$ corresponds to $\wp_{1,1,1,1,1}$.

In \cite{BBFor24} we have introduced the field of hyperelliptic functions of genus $g$ as the field of rational functions in $\wp_{k_1, k_2, \ldots, k_n}$, see also the definition of the subfield~$\mathcal{F}_g$ in Section~4 of the work \cite{BB22}. 
Hereafter we denote by $\mathcal{F}_g$ the field of rational functions in \eqref{feq} for the $g$-dimensional Kleinian sigma-function $\sigma(z, \lambda)$. We call $\mathcal{F}_g$ the field of hyperelliptic functions of genus $g$ for reasons described in \cite{BBFor24}.

In \cite{B25Gen} we have studied the generators of the field $\mathcal{F}_g$.

This work studies a set of relations in the field $\mathcal{F}_g$ that have arised from the main result of the work \cite{BB26} and of the close connection between the functions \eqref{feq} and the Korteweg--de Vries  hierarchy. The corresponding formulas in the $g$-dimensional case have first appeared in \cite{BB24}. In this work we rethink these formulas as relations in the field of hyperelliptic functions. Note that the set of relations obtained differs significantly from the relations described in Section 3 of \cite{B25Gen}.


\section{Main theorem} \label{S1}

\begin{thm}[Korteweg--de Vries relations in the field of hyperelliptic functions] \label{maint}
The following reations hold for odd positive integers $j$ and $k$ that are not greater than $2g - 1$:
\begin{align}
\wp_{1,1,1,1,j} &= 8 \wp_{1,1} \wp_{1,1,j} + 4 \wp_{1,1,1} \wp_{1,j} + 4 \wp_{1,1,j+2}, \label{gen1} \\
\wp_{1,j,k} &= \wp_{1,1,j+k-1} + \sum_{s=1}^{(k-1)/2} \wp_{1,1,2s-1} \wp_{1, j+k-2s-1} - \sum_{s=1}^{(k-1)/2} \wp_{1,2s-1} \wp_{1,1,j+k-2s-1}. \label{gen2}
\end{align}
In these relations we assume $\wp_{k_1, k_2, \ldots, k_n} = 0$ if one of the indices $k_m$ is greater than $2g - 1$.
\end{thm}

\begin{proof}
By Theorem 8.11 in \cite{BB22}, the function $\wp_{1,1}$ defines a solution $u = 2 \wp_{1,1}$ to the parametric Korteweg--de Vries hierarchy, see \cite{BB22} for the definitions and for the relations on the parameters. By Corollary 2 in \cite{BB26}, the function $\wp_{1,1}$ defines a solution $u = 2 \wp_{1,1}$ to the family of parametric Korteweg--de Vries hierarchies. The notion of family of parametric Korteweg--de Vries hierarchies was introduced in \cite{BB26}. 
The main result of \cite{BB26} states that there is a polynomial isomorphism between the family of parametric Korteweg--de Vries hierarchies and a sequence of infinite-dimensional polynomial dynamical systems in graded coordinates $b_{i,j}$, where $i \in \{1,2,3\}$, $j$ are odd positive integers, and $\deg(b_{i,j}) = i+j$. From this sequence, the following formulas are of interest, all the others being obtained as Corollaries of the relations described in section 5 of \cite{BB26}.
By formulas (40) and (41) in~\cite{BB24}, see also formulas (33) and (34) in \cite{BB26}, we have
\begin{align*}
\mathcal{D}_1(b_{3,j}) &= 8 b_{1,1} b_{2,j} + 4 b_{2,1} b_{1,j} + 4 b_{2,j+2}, \\
\mathcal{D}_k(b_{1,j}) &=
b_{2,j+k-1} + \sum_{s=1}^{(k-1)/2} b_{2,2s-1} b_{1, j+k-2s-1} - \sum_{s=1}^{(k-1)/2} b_{1,2s-1} b_{2,j+k-2s-1}.
\end{align*}
Using the correspondences (20) and (24) in \cite{BB24}, that agree with the isomorphism from \cite{BB26}, we obtain the relations \eqref{gen1} and \eqref{gen2}.

For a more direct proof of the formulas \eqref{gen1} and \eqref{gen2}, without a reference to the Korteweg--de Vries hierarchy, see Theorem 3.4 in \cite{BB24} together with the correspondences (20) and (24) in \cite{BB24}. 
\end{proof}

\section{Examples} \label{SGN}

\subsection{Genus $g = 1$ case} 

In this case we have $j = k = 1$ and the relation \eqref{gen1} becomes 
\begin{align}
\wp_{1,1,1,1,1} &= 12 \wp_{1,1} \wp_{1,1,1} \label{gen1rel}
\end{align}
while the relation \eqref{gen2} is trivial. We obtain equation \eqref{dWei3} in the notation \eqref{feq}.

\subsection{Genus $g = 2$ case}

In this case we have $j, k \in \{1, 3\}$ and the relations \eqref{gen1}, \eqref{gen2} become 
\begin{align}
\wp_{1,1,1,1,1} &= 12 \wp_{1,1} \wp_{1,1,1} + 4 \wp_{1,1,3}, \label{e10} \\
\wp_{1,1,1,1,3} &= 8 \wp_{1,1} \wp_{1,1,3} + 4 \wp_{1,1,1} \wp_{1,3} \label{e11} \\
\wp_{1,3,3} &= \wp_{1,1,1} \wp_{1,3} - \wp_{1,1} \wp_{1,1,3}. \label{e12} 
\end{align}
We omit the trivial relations and the relations that follow from the definition~\eqref{feq}.

These fomulas agree with the formulas of Section 6.1 in \cite{BEL97Book} in our notations. Namely, eq. \eqref{e12} coincides with eq. (6.11) in \cite{BEL97Book}, while eq. \eqref{e10} is obtained from eq. (6.16) in \cite{BEL97Book} via differentiating with respect to $z_1$. Eq. \eqref{e11} can be obtained from either eq. (6.16) 
in \cite{BEL97Book} via differentiating with respect to $z_3$ or eq. (6.17) 
in \cite{BEL97Book} via differentiating with respect to $z_1$, in both cases we use additionally the relation \eqref{e12}.

\subsection{Genus $g = 3$ case}

In this case we have $j, k \in \{1, 3, 5\}$ and the relations \eqref{gen1}, \eqref{gen2} become 
\begin{align}
\wp_{1,1,1,1,1} &= 12 \wp_{1,1} \wp_{1,1,1} + 4 \wp_{1,1,3}, \label{e13} \\
\wp_{1,1,1,1,3} &= 8 \wp_{1,1} \wp_{1,1,3} + 4 \wp_{1,1,1} \wp_{1,3} + 4 \wp_{1,1,5}, \label{e14} \\
\wp_{1,1,1,1,5} &= 8 \wp_{1,1} \wp_{1,1,5} + 4 \wp_{1,1,1} \wp_{1,5}, \label{e15} \\
\wp_{1,3,3} &= \wp_{1,1,1} \wp_{1, 3} - \wp_{1,1} \wp_{1,1,3} + \wp_{1,1,5}, \label{e16} \\
\wp_{1,3,5} &= \wp_{1,1,1} \wp_{1, 5} -  \wp_{1,1} \wp_{1,1,5}, \label{e17} \\
\wp_{1,5,5} &=  \wp_{1,1,3} \wp_{1,5} - \wp_{1,3} \wp_{1,1,5}. \label{e18}
\end{align}
We omit the trivial relations and the relations that follow from the definition~\eqref{feq}.

These fomulas agree with the formulas of Section 9 in \cite{B3} in our notations. Namely, the equations \eqref{e16}, \eqref{e17} and \eqref{e18} coincide with the formulas for $p_7$, $p_9$ and $p_{11}$ in \cite{B3} while the  
equations \eqref{e13}, \eqref{e14} and \eqref{e15} correspond to $\mathcal{L}_1(x_4)$, $\mathcal{L}_1(y_6)$ and $\mathcal{L}_1(z_8)$ in the notation of~\cite{B3}, where the operator $\mathcal{L}_1$ is given explicitly.

One can see that these formulas differ from the formulas in Section 4.2.2.1 of \cite{BEL97Book}. For example, the formulas \eqref{e16}, \eqref{e17} and \eqref{e18} differ by the signs, which might be due to a misprint.
 
\subsection{Genus $g = 4$ case}

In this case we have $j, k \in \{1, 3, 5, 7\}$ and the relations \eqref{gen1}, \eqref{gen2} become 
\begin{align}
\wp_{1,1,1,1,1} &= 12 \wp_{1,1} \wp_{1,1,1} + 4 \wp_{1,1,3}, \label{e20} \\
\wp_{1,1,1,1,3} &= 8 \wp_{1,1} \wp_{1,1,3} + 4 \wp_{1,1,1} \wp_{1,3} + 4 \wp_{1,1,5}, \\
\wp_{1,1,1,1,5} &= 8 \wp_{1,1} \wp_{1,1,5} + 4 \wp_{1,1,1} \wp_{1,5} + 4 \wp_{1,1,7}, \\
\wp_{1,1,1,1,7} &= 8 \wp_{1,1} \wp_{1,1,7} + 4 \wp_{1,1,1} \wp_{1,7}, \\
\wp_{1,3,3} &= \wp_{1,1,1} \wp_{1,3} - \wp_{1,1} \wp_{1,1,3} + \wp_{1,1,5}, \label{e24} \\
\wp_{1,3,5} &= \wp_{1,1,1} \wp_{1,5} - \wp_{1,1} \wp_{1,1,5} + \wp_{1,1,7}, \\
\wp_{1,3,7} &= \wp_{1,1,1} \wp_{1,7} - \wp_{1,1} \wp_{1,1,7}, \\
\wp_{1,5,5} &= \wp_{1,1,3} \wp_{1,5} - \wp_{1,3} \wp_{1,1,5} + \wp_{1,1,1} \wp_{1,7} - \wp_{1,1} \wp_{1,1,7}, \\
\wp_{1,5,7} &=  \wp_{1,1,3} \wp_{1, 7} - \wp_{1,3} \wp_{1,1,7}, \\
\wp_{1,7,7} &=  \wp_{1,1,5} \wp_{1, 7} - \wp_{1,5} \wp_{1,1,7}.
\end{align}
We omit the trivial relations and the relations that follow from the definition~\eqref{feq}.

\subsection{Genus $g = 5$ case}

In this case we have $j, k \in \{1, 3, 5, 7, 9\}$ and the relations \eqref{gen1} and \eqref{gen2} become 
\begin{align}
\wp_{1,1,1,1,1} &= 12 \wp_{1,1} \wp_{1,1,1} + 4 \wp_{1,1,3}, \label{e30} \\
\wp_{1,1,1,1,3} &= 8 \wp_{1,1} \wp_{1,1,3} + 4 \wp_{1,1,1} \wp_{1,3} + 4 \wp_{1,1,5}, \\
\wp_{1,1,1,1,5} &= 8 \wp_{1,1} \wp_{1,1,5} + 4 \wp_{1,1,1} \wp_{1,5} + 4 \wp_{1,1,7}, \\
\wp_{1,1,1,1,7} &= 8 \wp_{1,1} \wp_{1,1,7} + 4 \wp_{1,1,1} \wp_{1,7} + 4 \wp_{1,1,9}, \\
\wp_{1,1,1,1,9} &= 8 \wp_{1,1} \wp_{1,1,9} + 4 \wp_{1,1,1} \wp_{1,9}, \\
\wp_{1,3,3} &= \wp_{1,1,1} \wp_{1,3} - \wp_{1,1} \wp_{1,1,3} + \wp_{1,1,5}, \label{e35} \\
\wp_{1,3,5} &= \wp_{1,1,1} \wp_{1,5} - \wp_{1,1} \wp_{1,1,5} + \wp_{1,1,7}, \\
\wp_{1,3,7} &= \wp_{1,1,1} \wp_{1,7} - \wp_{1,1} \wp_{1,1,7} + \wp_{1,1,9}, \\
\wp_{1,3,9} &= \wp_{1,1,1} \wp_{1,9} - \wp_{1,1} \wp_{1,1,9}, \\
\wp_{1,5,5} &= \wp_{1,1,3} \wp_{1,5} - \wp_{1,3} \wp_{1,1,5} + \wp_{1,1,1} \wp_{1,7} - \wp_{1,1} \wp_{1,1,7} + \wp_{1,1,9}, \\
\wp_{1,5,7} &= \wp_{1,1,3} \wp_{1,7} - \wp_{1,3} \wp_{1,1,7} + \wp_{1,1,1} \wp_{1,9} - \wp_{1,1} \wp_{1,1,9}, \\
\wp_{1,5,9} &= \wp_{1,1,3} \wp_{1,9} - \wp_{1,3} \wp_{1,1,9}, \\
\wp_{1,7,7} &= \wp_{1,1,5} \wp_{1,7} - \wp_{1,5} \wp_{1,1,7} + \wp_{1,1,3} \wp_{1,9} - \wp_{1,3} \wp_{1,1,9}, \\
\wp_{1,7,9} &= \wp_{1,1,5} \wp_{1,9} - \wp_{1,5} \wp_{1,1,9}, \\
\wp_{1,9,9} &= \wp_{1,1,7} \wp_{1,9} - \wp_{1,7} \wp_{1,1,9}. 
\end{align}
We omit the trivial relations and the relations that follow from the definition~\eqref{feq}.

\subsection{Remarks}

We see that the relations for $g$ and $g+1$ coincide after $g$ is sufficiently large, e.g. the equations \eqref{e10}, \eqref{e13}, \eqref{e20} and \eqref{e30} coincide, as well as the equations \eqref{e16}, \eqref{e24} and \eqref{e35} coincide, and they also coincide with the corresponding relations for smaller~$g$ if we assume $\wp_{k_1, k_2, \ldots, k_n} = 0$ if one of the indices $k_m$ is greater than $2g - 1$. The property of such formulas to be consistent with the growth of the genus $g$ was used in our constructions in \cite{BB22} and allowed to obtain the formulas \eqref{gen1} and \eqref{gen2} that are valid for any genus.

\section{Role of the Korteweg--de Vries relations} \label{S4}

The name ``Korteweg--de Vries relations'' is due to the direct connection of the relations~\eqref{gen1} and \eqref{gen2} to the equations of the Korteweg--de Vries hierarchy written down in the coordinates introduced in \cite{BB26}. 

The functions $\wp_{1,k}$, where $k$ is a positive integer not greater than $2g - 1$, see \eqref{feq}, considered as functions in $z$ with parameters $\lambda$, for fixed~$\lambda$ such that the curve \eqref{hecur} is hyperelliptic, define Abelian functions on the Jacobian variety of the curve \eqref{hecur}, see Proposition 1.2 in \cite{BEL97Book}. In the work \cite{BEL97Art} it was proposed to consider these functions and their derivatives with respect to $z_1, z_3, \ldots, z_{2g-1}$ as basis functions in the field of meromorphic functions on hyperelliptic Jacobian varieties. Algebraic relations between the derivatives were described. By Proposition 4.2 in \cite{BEL97Book} it was shown that the set of functions $\wp_{1,k}$, $\wp_{1,1,k}$, $\wp_{1,1,1,k}$, where $k$ is a positive integer not greater than $2g - 1$, is algebraically closed with respect to differentiation over $z_1, z_3, \ldots, z_{2g-1}$.

Theorem \ref{maint} gives a new direct proof of this proposition in the case of the curve \eqref{hecur}. Namely, formulas \eqref{gen1} and \eqref{gen2} give the explicit expressions of the derivatives in terms of the functions $\wp_{1,k}$, $\wp_{1,1,k}$, $\wp_{1,1,1,k}$, where $k$ is a positive integer not greater than $2g - 1$. Let us note that in the case considered the coefficients in these expressions are not only rational, as by Proposition 4.2 in \cite{BEL97Book}, but also integer.

The expressions for the derivatives of $\wp_{1,1,k}$ and $\wp_{1,1,1,k}$ with respect to $z_j$ are obtained by differentiating eq. \eqref{gen2} via $z_1$ and applying eq. \eqref{gen1} for $\wp_{1,1,1,k}$. The results of these direct calculations are the following: 
\[
\wp_{1,1,j,k} = \wp_{1,1,1,j+k-1} + \sum_{s=1}^{(k-1)/2} \wp_{1,1,1,2s-1} \wp_{1, j+k-2s-1} - \sum_{s=1}^{(k-1)/2} \wp_{1,2s-1} \wp_{1,1,1,j+k-2s-1}
\]
and
\begin{multline*}
\wp_{1,1,1,j,k} = 8 \wp_{1,1} \wp_{1,1,j+k-1} + 4 \wp_{1,1,1} \wp_{1,j+k-1} + 4 \wp_{1,1,j+k+1}+ \\
 + \sum_{s=1}^{(k-1)/2} \wp_{1,1,1,2s-1} \wp_{1,1,j+k-2s-1} - \sum_{s=1}^{(k-1)/2} \wp_{1,1,2s-1} \wp_{1,1,1,j+k-2s-1} + \\
+ \sum_{s=1}^{(k-1)/2} (8 \wp_{1,1} \wp_{1,1,2s-1} + 4 \wp_{1,1,1} \wp_{1,2s-1} + 4 \wp_{1,1,2s+1}) \wp_{1,j+k-2s-1} - \\ - \sum_{s=1}^{(k-1)/2} \wp_{1,2s-1} (8 \wp_{1,1} \wp_{1,1,j+k-2s-1} + 4 \wp_{1,1,1} \wp_{1,j+k-2s-1} + 4 \wp_{1,1,j+k-2s+1}).
\end{multline*}

We conclude that rational functions in $\wp_{1,k}$, $\wp_{1,1,k}$, $\wp_{1,1,1,k}$ form a subfield in the field of meromorphic functions on hyperelliptic Jacobian varieties that is closed with respect to differentiation over $z_1, z_3, \ldots, z_{2g-1}$. Theorem 4.1 in \cite{BB23} expands on this result.


\begin{thebibliography}{99}

\bibitem{WW}
\textsc{E.\,T.\,Whittaker, G.\,N.\,Watson}, 
\emph{A Course of Modern Analysis},
Reprint of 4th (1927) ed., Vol 2., Transcendental functions,
Cambridge Univ. Press, Cambridge, 1996.

\bibitem{BEL97Art}
V.~M.~Buchstaber, V.~Z.~Enolskii, D.~V.~Leikin,\,
\emph{Hyperelliptic Kleinian functions and applications}, ``Solitons, Geometry and Topology: On the Crossroad'', Adv. Math. Sci., AMS Transl., 179:2, Providence, RI, 1997, 1--34.

\bibitem{BEL97Book}
V.~M.~Buchstaber, V.~Z.~Enolskii, D.~V.~Leikin,
\emph{Kleinian functions, hyperelliptic Jacobians and applications},
Reviews in Mathematics and Math. Physics, 10:2, Gordon and Breach, London, 1997, 3--120.

\bibitem{BB22}
\textsc{E.\,Yu.\,Bunkova, V.\,M.\,Buchstaber},
\emph{Parametric Korteweg--de Vries Hierarchy and Hyperelliptic Sigma Functions}, Funct. Anal. Appl., 56:3 (2022), 169--187.

\bibitem{BB24}
\textsc{V.\,M.\,Buchstaber, E.\,Yu.\,Bunkova}, 
\emph{Polynomial dynamical systems associated with the KdV hierarchy}, Part. Differ. Equ. in Appl. Math., 12 (2024), 100928, 6 pp.

\bibitem{BB26}
\textsc{V.\,M.\,Buchstaber, E.\,Yu.\,Bunkova}, \emph{Polynomial isomorphism of the family of parametric Korteweg--de Vries hierarchies}, Theoret. and Math. Phys., 228:3 (2026), 1494--1512.



\bibitem{BBFor24}
\textsc{V.\,M.\,Buchstaber, E.\,Yu.\,Bunkova}, \emph{Formulas for Differentiating Hyperelliptic Functions with Respect to Parameters and Periods}, Proc. Steklov Inst. Math., 325 (2024), 60--73.


\bibitem{B25Gen}
\textsc{E.\,Yu.\,Bunkova}, \emph{Generators in the field of hyperelliptic functions}, 2025, arXiv: 2512.18366

\bibitem{B3}
\textsc{E.\,Yu.\,Bunkova},
\emph{Differentiation of genus 3 hyperelliptic functions},
European Journal of Mathematics, 4:1 (2018), 93--112.

\bibitem{BB23}
\textsc{E.\,Yu.\,Bunkova, V.\,M.\,Buchstaber},
\emph{Explicit Formulas for Differentiation of Hyperelliptic Functions}, Math. Notes, 114:6 (2023), 1159--1170.




\end{thebibliography}
\end{document}